\documentclass[11pt,reqno]{amsart}
\usepackage[T1]{fontenc}
\usepackage{lmodern,amssymb,mathtools,booktabs,microtype}
\usepackage[letterpaper,textwidth=6in,textheight=8.8in,centering]{geometry}
\usepackage[hidelinks]{hyperref}
\hypersetup{pdftitle={Two non-P-recursive counts of standard Young tableaux with restricted runs},
  pdfauthor={Vincent Zhu (research direction)},
  pdfsubject={Conjectures 1a and 1b of Kauers and Zeilberger}}
\newtheorem{theorem}{Theorem}
\newtheorem{proposition}[theorem]{Proposition}
\newtheorem{lemma}[theorem]{Lemma}
\newcommand{\ii}{\mathrm i}
\newcommand{\T}{^{\mathsf T}}
\newcommand{\Sch}{\mathcal S}
\newcommand{\HH}{\mathcal H}
\newcommand{\GF}{\mathcal F}
\newcommand{\repo}{https://github.com/vzhu08/math-results}
\newcommand{\source}[2]{\href{\repo/blob/d23ccfb209580785e86ebab49893e41150255f46/results/young-runs/#1}{#2}}
\begin{document}
\title[Tableaux with restricted runs]{Two non-P-recursive counts of\\ standard Young tableaux with restricted runs}
\author{Vincent Zhu}
\thanks{Research direction by Vincent Zhu. OpenAI Codex developed the arguments,
performed the calculations and wrote the Lean formalizations under his direction.}
\date{15 December 2026 (version 3)}
\begin{abstract}
We prove two conjectures of Kauers and Zeilberger on standard Young
tableaux of shape $(n,n,n)$. Forbidding runs of length one, or requiring
all runs to have odd length, gives a counting sequence that satisfies
no eventual linear recurrence with polynomial coefficients. In both
cases the first term of logarithmic degree $m$ in the expansion of
the generating function occurs at order $3m$, for every $m\ge1$.
We obtain these terms by reflecting plane waves at the two sides of
a quadrant and computing the contribution of the corner.
\end{abstract}
\maketitle

\section{The two run restrictions}\label{intro}

Let $T$ be a standard Young tableau with three rows of length $n$.
A \emph{run} is a maximal interval of consecutive integers in one row.
For example, the tableau
\[
 \begin{array}{ccc} 1&2&5\\3&4&7\\6&8&9 \end{array}
\]
has runs of lengths $2,1$ in its first row. We count a tableau in
$G(n)$ if every run has length at least two, and in $H(n)$ if every
run has odd length. The second condition allows singletons, so the two restrictions
are incomparable. For instance, writing down the row of each label in
order, $112233$ contributes to $G(2)$ alone, while $123123$ contributes
to $H(2)$ alone. In both counts we include the empty tableau.

Without either restriction the hook-length formula gives
$2(3n)!/(n!(n+1)!(n+2)!)$, so even a recurrence of order one suffices.
Kauers and Zeilberger \cite[pp.~6--7]{KZ} searched for recurrences
for $G$ and $H$ using several thousand terms. They conjectured that
neither sequence is P-recursive.

\begin{theorem}[Kauers--Zeilberger conjectures 1a and 1b]\label{main}
Let $a_n=G(n)$ or $a_n=H(n)$. For all integers $d,N\ge0$ and every family
$p_0,\ldots,p_d\in\mathbb C[X]$ of polynomials, at least one of which
is nonzero, there exists $n\ge N$ for which
\[
                 \sum_{j=0}^d p_j(n)a_{n+j}\ne0 .
\]
\end{theorem}

Kauers and Zeilberger also predicted asymptotics of the form
$c\mu^n n^{-4}$ for these two sequences, with $\mu=8$ and
$\mu=7+5\sqrt2$, respectively. Padhi \cite[\S9]{P} treats these
asymptotic conjectures. The exponent $-4$ alone cannot rule out a
recurrence, as the example $\mu^n/(n+1)^4$ shows.
We shall instead use the successive powers of a logarithm in the
singular expansion. For logarithmic terms in other quadrant models,
obtained by elliptic methods, see Elvey Price, Nessmann and Raschel
\cite{ENR}.

Put $\GF(t)=\sum_{n\ge0}a_n t^{3n}$ and let $f$ be the ordinary
generating function for the permitted lengths of a single run.
We use $r=f/(1+f)$ and the local coordinate $\delta=1-3r(t)$.
The following table gives $r=N/D$ and the positive solution $t_*$
of $f(t_*)=1/2$.
\begin{equation}\label{models}
\begin{array}{c|cccc}
 & f(z)&N(z)&D(z)&t_*\\ \hline
 G & z^2/(1-z)&z^2&1-z+z^2&1/2\\
 H & z/(1-z^2)&z&1+z-z^2&\sqrt2-1
\end{array}
\end{equation}
As $r'(t_*)>0$, the inverse $t=t(\delta)$ is analytic at zero.

\begin{proposition}\label{expansion}
For each model there are polynomials $q_n$ such that, for every
integer $N\ge0$, as $\delta\downarrow0$,
\begin{equation}\label{series}
 \GF(t(\delta))=\sum_{n=0}^N \delta^n q_n(\log\delta)+o(\delta^N).
\end{equation}
One has $\deg q_n\le\lfloor n/3\rfloor$, with $\deg q_{3m}=m$ for
all $m\ge1$.
\end{proposition}

\begin{proof}[Proof of Theorem~\ref{main} assuming Proposition~\ref{expansion}]
Suppose that the recurrence holds on a tail. Set $D_t=t\,d/dt$.
Multiplying the recurrence by $t^{3(n+d)}$ and summing shows that
\[
 \sum_{j=0}^d t^{3(d-j)}p_j(D_t/3-j)\GF(t)
\]
is a polynomial. Distinct shifts give distinct powers of $t$,
so the differential operator is nonzero. Differentiating sufficiently
many times annihilates the polynomial and leaves a nonzero operator.
The series converges for $0\le t<t_*$ by Lemma~\ref{walk} below.

Change variables to $\delta$ and write $E=\delta\,d/d\delta$.
After removing a common power of $\delta$ the equation is
\begin{equation}\label{euler}
 \sum_{k\ge0}\delta^k b_k(E)\GF(t(\delta))=0,\qquad b_0\ne0.
\end{equation}
Indeed, $\delta^j(d/d\delta)^j=E(E-1)\cdots(E-j+1)$. The $b_k$
have bounded degrees and arise by expanding analytic coefficients.

To compare terms in \eqref{euler} we need no derivative estimates on
the remainder in \eqref{series}. Write $\delta=\eta x$, $1<x<2$, so
$E=x\,d/dx$. Test the equation against a smooth function of compact
support in this interval, transferring the derivatives by integration
by parts. The error is uniformly $o(\eta^N)$ and the rescaled
coefficients have bounded derivatives of every fixed order. Thus the
integrated error is still $o(\eta^N)$. Uniqueness of a finite expansion
in powers of $\eta$ and $\log\eta$ gives the coefficient identities
as distributions in $x$, hence pointwise since the coefficients are
smooth. Replacing $\log\eta+\log x$ by $z$ gives
\[
 b_0(n+\partial_z)q_n(z)=
 -\sum_{k=1}^n b_k(n-k+\partial_z)q_{n-k}(z).
\]
At $n=3m$ the right side has degree at most $m-1$. On the left the
coefficient of $z^m$ is $b_0(3m)[z^m]q_{3m}$. Consequently $b_0$
vanishes at every positive multiple of three, a contradiction.
\end{proof}

It remains to prove Proposition~\ref{expansion}. We first write
$\GF$ as an entry of the inverse of a walk operator. Each of the two
boundary conditions admits a reflection formula. Combining the two
reflections leaves an exponentially small error away from the corner.
At order three the error contributes a rank-one logarithmic term.
This is why just two scalar inequalities suffice to decide whether
all the coefficients $[z^m]q_{3m}(z)$ are nonzero.

\section{The walk in the quadrant}\label{quadrant}

Record the row containing each successive label. The resulting word
determines the tableau since each row increases. If a prefix has
letter counts $k_1,k_2,k_3$, the column inequalities are equivalent
to $k_1\ge k_2\ge k_3$ in every prefix. Thus the two gaps
$(k_1-k_2,k_2-k_3)$ trace a walk in $Q=\mathbb N_0^2$ from $o=(0,0)$
to itself, with steps
\[
 d_1=(1,0),\qquad d_2=(-1,1),\qquad d_3=(0,-1).
\]
On $\ell^2(Q)$ let $S_b u(X)=u(X+d_b)$, extending $u$ by zero.
Define
\[
 L(t)=I-\sum_{b=1}^3 r(tS_b),\qquad L_*=L(t_*).
\]
Each $S_b^k$ is the compression of translation by $kd_b$, since a
straight run with both endpoints in $Q$ lies in $Q$.

\begin{lemma}\label{walk}
For $0\le t<t_*$ the operator $L(t)$ is invertible and
\begin{equation}\label{origin}
             \GF(t)=(L(t)^{-1})_{oo}.
\end{equation}
Writing $\nabla_b$ for the first difference along $d_b$ on the zero
extension, we have
\begin{equation}\label{energy}
 \Re\langle u,L_*u\rangle\ge C^{-1}\sum_{b=1}^3\|\nabla_b u\|_2^2,
 \qquad C=21\ \text{for }G,\quad C=12\ \text{for }H .
\end{equation}
\end{lemma}

\begin{proof}
Expand the inverse formally. A maximal block of factors with a common
direction has generating function $r+r^2+\cdots=f$. This assigns
weight one to each allowed run and zero to every other run. Return
to $o$ forces the three counts to agree, giving \eqref{origin}.
Dropping the quadrant and endpoint restrictions gives the majorant
$1/(1-3r(t))=(1+f(t))/(1-2f(t))$, convergent for $|t|<t_*$.

On the torus $\theta_1+\theta_2+\theta_3=0\bmod 2\pi$, the Fourier
multiplier before compression is
\[
 \lambda(t,\theta)=1-\sum_b r(te^{\ii\theta_b}),
 \qquad \text{with wave } \exp\bigl(\ii(i\theta_1-j\theta_3)\bigr).
\]
Here $\ii^2=-1$ and $(i,j)\in Q$. Both denominators in \eqref{models}
are zero-free on $|z|\le t_*$. Since $|f(te^{\ii\theta})|\le f(t)$
and $\max_{|w|\le a}\Re(w/(1+w))=a/(1+a)$ for $0\le a<1$, we have
$\Re\lambda\ge\delta$. For $t<t_*$ the same positive lower bound
on the real parts of $L$ and its adjoint gives closed and dense range.
Analytic continuation along the interval now gives \eqref{origin}.

For $q=\cos\theta$, substitution yields
\[
 \frac{1/3-\Re r(t_*e^{\ii\theta})}{1-q}
 =\begin{cases}
 (q+11/4)/(6(q^2-5q/4+13/16))& G,\\
 (q+3/2)/(3(-q^2+q+9/4))& H .
 \end{cases}
\]
Clearing denominators on $[-1,1]$ gives lower bounds $2/21$ and
$1/6$, respectively. Plancherel's identity gives \eqref{energy},
since $|1-e^{\ii\theta}|^2=2(1-q)$.
\end{proof}

The quotient with $r(t)$ in place of $1/3$ extends continuously
through $\theta=0$. Hence near $t_*$, with a fixed $c>0$,
\begin{equation}\label{elliptic}
 \Re\lambda\ge\delta+cW(\theta),\qquad W(\theta)=\sum_b(1-\cos\theta_b).
\end{equation}
Write $Ju(i,j)=u(j,i)$. Reflection exchanges the steps with their
negatives up to permutation, so $L\T=JLJ$. Throughout, a superscript
$\mathsf T$ means transpose without conjugation. Inner products in
norm estimates are Hermitian.

\section{Reflection at the two walls}\label{waves}

For $xyz=1$ the wave $x^iz^{-j}$ has multipliers $x,y,z$ in the three
directions. Interchanging $x$ and $y$ preserves both the eigenvalue
and the restriction to $i=0$. A pair of such waves alone does not
generally cancel the two poles of $r$. A third wave, decaying in
$i$, supplies the missing coefficient.

\subsection{The third wave}
For $u,v$ near $1$, set $p=uv$ and $\sigma=r(tu)+r(tv)$. We seek a
second pair $a,b$ with product $p$ and the same value of $\sigma$.
After clearing denominators, the equation for the sum of the two
roots is quadratic. One solution is $u+v$. By the sum of the roots
the other is
\[
 \ell=\begin{cases}
 (\sigma+pt^2(\sigma-1))/(t(\sigma-1))-u-v &G,\\
 (1-\sigma)(pt^2-1)/(\sigma t)-u-v &H.
 \end{cases}
\]
Take $a=a(u,v)$ and $b=b(u,v)$ to be the inner and outer roots of
$w^2-\ell w+p=0$. At $t=t_*$ and $u=v=1$ we have $a=1/b$ and
\[
 b=\frac{-11-\sqrt{105}}4\quad (G),\qquad
 b=\frac{-3-\sqrt5}2\quad (H).
\]
Thus $|a|<1<|b|$ locally. Both roots are analytic and symmetric in
$u,v$, and neither $ta$ nor $tb$ is a pole of $r$.

For each root $\rho$ of $D$ put
\[
 c_\rho=-\frac{N(\rho)}{\rho D'(\rho)},\qquad
 h_\rho(u)=\frac{tu}{\rho-tu},\qquad
 r(tu)=\sum_\rho c_\rho h_\rho(u).
\]
With $d(u)=u/D(tu)$ define
\[
 F(u,v)=d(u)(u-b),\qquad
 A(u,v)=\frac{d(u)d(v)(v-u)}{d(b)} .
\]
The quotient $h_\rho(u)/d(u)$ is affine in $u$. Interpolating at
$u,v,b$ therefore gives, for each pole separately,
\begin{equation}\label{cancel}
 F(u,v)h_\rho(v)-F(v,u)h_\rho(u)+A(u,v)h_\rho(b)=0.
\end{equation}

\subsection{The alternating sum}
Take $u_l=e^{\ii\theta_l}$ near $1$, with $u_1u_2u_3=1$.
For each permutation $\pi=(l,m,n)$ of $(1,2,3)$ write
$(x,y,z)=(u_l,u_m,u_n)$. Form $\Phi_\theta(i,j)$ by adding the
products in the last two columns below, each multiplied by
$\operatorname{sgn}(\pi)/F(1,1)^3$ at the current value of $t$.
\begin{center}
\begin{tabular}{@{}lll@{}}
\toprule
Permutations & Amplitude & Wave\\
\midrule
All & $F(x,y)F(x,z)F(y,z)$ & $x^i z^{-j}$\\
$l<m$ & $A(x,y)F(x,z)F(y,z)$ & $a(x,y)^i z^{-j}$\\
$m<n$ & $F(x,y)F(x,z)A(y,z)$ & $x^i b(y,z)^{-j}$\\
\bottomrule
\end{tabular}
\end{center}
Since $A(u,v)=-A(v,u)$, each restricted sum equals half the
corresponding sum over all permutations. In particular $\Phi_\theta$
is alternating in the three inputs.

\begin{lemma}\label{residual}
The residual $E_\theta=(L-\lambda)\Phi_\theta$ is alternating and
decays exponentially in $i+j$ uniformly near the critical parameters,
even for complex inputs. It is given by the last two rows of the table
with their signed amplitudes retained and their waves replaced by
\begin{equation}\label{error}
 \begin{aligned}
 &\sum_\rho c_\rho h_\rho(z)a(x,y)^i(t/\rho)^j,\\
 &\sum_\rho c_\rho h_\rho(a(y,z))
              \bigl(t/(\rho b(y,z))\bigr)^i b(y,z)^{-j}.
 \end{aligned}
\end{equation}
\end{lemma}

\begin{proof}
Consider any row with multipliers $(X,Y,Z)$. The bulk eigenvalue
is $\lambda$ by the construction of $a,b$. Only directions 2 and 3
lose steps at the boundary. For each pole the two corrections to
$L$ applied to the wave are
\[
 c_\rho h_\rho(Y)(t/\rho)^i Z^{-i-j},
 \qquad c_\rho h_\rho(Z)X^i(t/\rho)^j.
\]
Indeed the second direction stops after $i$ steps and the third
after $j$. Finite geometric summation gives these differences even
when $|tY/\rho|$ or $|tZ/\rho|$ exceeds one. In the first direction
$|tX/\rho|<1$ throughout.

Pair the ordinary waves indexed by $(x,y,z)$ and $(y,x,z)$ with
the second row. Their corrections in direction 2 cancel by
\eqref{cancel}. Pair $(x,y,z)$ and $(x,z,y)$ with the third row to
cancel the corrections in direction 3. Each additional wave still
has a correction from the opposite wall, giving \eqref{error}.
Both bases in each remaining product have modulus strictly less
than one. Alternation follows from the symmetry of $\lambda$.
\end{proof}

\section{A factorization of the inverse}\label{factor}

We now construct an operator $K$ from the waves and set $T=LK$.
The useful distinction is that $T^{-1}$ stays bounded at the critical
point, while $L^{-1}$ need only be evaluated on localized data.
For $m\ge0$ write
\[
 \|f\|_{\HH_m}=\|(1+i+j)^m f\|_2,\qquad
 \Sch=\bigcap_{m=0}^\infty\HH_m .
\]
Let $d\mu$ be Haar probability measure on the torus divided by six.
Choose a smooth radial cutoff $0\le\chi\le1$, equal to one on the
ball of radius $\epsilon/2$ and supported in the ball of radius
$\epsilon$ about zero. With $\Psi_\theta=-J\Phi_\theta$ put
\begin{equation}\label{operators}
\begin{aligned}
 K&=MI+\int\chi\,\frac{\Phi_\theta\Psi_\theta\T}{\lambda}\,d\mu,
 & \mathcal B&=\int\chi\,\frac{E_\theta\Psi_\theta\T}{\lambda}\,d\mu,\\
 \mathcal A&=ML+\int\chi\,\Phi_\theta\Psi_\theta\T\,d\mu,
 & T&=\mathcal A+\mathcal B .
\end{aligned}
\end{equation}
Here $K(0)$ and $T(0)$ denote evaluation at $\delta=0$.

\begin{proposition}\label{bounded}
For sufficiently small fixed $\epsilon$ and then sufficiently large
fixed $M$, the following hold uniformly for $0\le\delta\ll1$.
\begin{enumerate}
\item $\mathcal A,T$ are invertible on $\ell^2(Q)$ and their inverses are
bounded on each $\HH_m$. In particular $T(0)$ is a bijection of $\Sch$.
\item $K$ maps $\HH_5$ boundedly to $\ell^2$ and $LK=T$ on $\Sch$.
For $\delta>0$ this identity holds on $\ell^2$, with $K$ bounded
for each such $\delta$.
\end{enumerate}
\end{proposition}

\begin{proof}
\emph{Comparison with the ordinary alternant.}
Consider
\[
 U_\theta(i,j)=\sum_{\pi\in S_3}\operatorname{sgn}(\pi)\,
                  x^{i+1} z^{-j-1}.
\]
We have $-JU_\theta=\overline U_\theta$ and
$\int U_\theta\overline U_\theta\T\,d\mu=I$ on the full torus.
Indeed the frequency triple $(i+1,0,-j-1)$ is strictly decreasing.
Sorting any permutation recovers the two gaps even modulo a common
translation, and the six permutations are distinct. Fourier
orthogonality now gives the identity, including the factor $1/6$.

On the cutoff ball the maps $f\mapsto\Phi_\theta\T f,\Psi_\theta\T f$
into $L^2(d\mu)$ differ in norm by $O(\epsilon)$ from the analogous
maps for $U_\theta,\overline U_\theta$. For the ordinary waves the
amplitudes agree at $\theta=0$, so this follows from Plancherel.
In the second row the amplitude is $O(|\theta|)$, the $i$ dependence
is bounded by $r_0^i$ for some $r_0<1$, and $z^{-j}$ is a Fourier
mode. Apply one-dimensional Plancherel in $j$ and sum over $i$ by
Cauchy--Schwarz with the factor $r_0^i$. The third row interchanges
the coordinates. Duality gives the corresponding synthesis bounds.

For $\delta>0$ the multiplier $1/\lambda$ is bounded. Thus $K$ is
bounded, and Lemma~\ref{residual} gives $LK=T$ by testing first on
finitely supported vectors. To include zero, alternation gives
\[
 |\Psi_\theta(i,j)|\le c_1|\theta|^3(1+i+j)^3,\qquad
 \|E_\theta\|_{\HH_m}\le c_m'|\theta|^3 .
\]
An analytic alternating function is divisible by the Vandermonde
product. To apply this off the surface $u_1u_2u_3=1$, divide each
input by the local cube root of their product. Three derivatives of
the waves on real angles cost at most the displayed cubic weight,
and \eqref{error} absorbs every polynomial weight. As
$\sum_{i,j}(1+i+j)^{-4}<\infty$, Cauchy--Schwarz and \eqref{elliptic}
give $|\Psi_\theta\T f/\lambda|\le c_2|\theta|\|f\|_{\HH_5}$.
The synthesis bound proves the assertion about $K$. For $LK=T$
at zero, each exponentially summable row of $L_*$ can be interchanged
with the integral, since the waves are uniformly bounded pointwise.

\emph{Coercivity.}
By \eqref{elliptic} and the estimate for $E_\theta$,
\[
 \|\mathcal B\|_{\ell^2\to\HH_m}\le
 O(1)\left(\int_{|\theta|\le\epsilon}
             \frac{\|E_\theta\|_{\HH_m}^2}{|\lambda|^2}\,d\mu
       \right)^{1/2}=O_m(\epsilon^2).
\]
For the ordinary alternant,
\[
 \int W|\overline U_\theta\T f|^2\,d\mu
 \le 3\sum_b\|\nabla_b f\|_2^2.
\]
Bound the squared sum by six times the sum of squares and use
permutation invariance of $W$ and Plancherel for the zero extension.
Outside the inner ball $W\ge c_3\epsilon^2$. The comparison proved
above therefore yields
\[
 \Re\langle f,(\mathcal A-ML)f\rangle
 \ge (1-O(\epsilon))\|f\|_2^2
     -O(\epsilon^{-2})\sum_b\|\nabla_b f\|_2^2 .
\]
Choose $\epsilon$ small enough to absorb the norm errors, including
$\mathcal B$, and then $M$ large enough to absorb the difference term by
\eqref{elliptic}. Both $\mathcal A$ and $T$ have real part at least $I/2$.
The same holds for their adjoints, so the inverse norms are at most two.

\emph{Polynomial weights.}
For fixed cutoff the kernel of $\mathcal A$ and each of its $\delta$
derivatives decay faster than any power of $1+|X-Y|$, uniformly in
$\delta$. To see this, the kernel of $L$ already has exponential
decay. In the integral a wave at $X=(i,j)$ has frequency a permutation
of $(i,0,-j)$, with a coordinate replaced by zero if the corresponding
factor decays exponentially. Derivatives of any fixed order preserve
exponential decay in the omitted coordinate. The frequencies from
$\Psi_\theta(Y)$ are negatives of the same type, since $J$ exchanges
the gaps.

Project the triples onto the plane of sum zero. The norm of the
difference of the projections is equivalent to the norm of the
resulting Fourier frequency. The rearrangement inequality minimizes
this distance by pairing the sorted triples. Their gaps are linear
functions of the sorted projections, so the frequency controls the
distance between the reduced points. The omitted coordinates have
exponential factors. Repeated integration by parts on the smooth
support proves the claim.

In particular $\mathcal A$ is smooth on every $\HH_m$. For its inverse put
$w_R(X)=\min(1+i+j,R)$. For $m\ge1$,
\[
 |w_R(X)^m-w_R(Y)^m|
 \le c_m(1+|X-Y|)^m(1+Y_1+Y_2)^{m-1}.
\]
The weighted row and column sums are uniformly bounded. Hence
$[\mathcal A,w_R^m]$ maps $\HH_{m-1}$ boundedly to $\ell^2$ with
norm independent of $R$.

Apply the unweighted inverse bound to $w_R^m \mathcal A^{-1}f$ to obtain
\[
 \|w_R^m \mathcal A^{-1}f\|_2
 \le 2\|f\|_{\HH_m}+c_m'\|\mathcal A^{-1}f\|_{\HH_{m-1}} .
\]
Induction and passage to the limit prove the weighted bounds.
The identity
$T^{-1}=\mathcal A^{-1}(I-\mathcal B T^{-1})$ gives the bound for $T^{-1}$,
since $\mathcal B$ maps $\ell^2$ to $\HH_m$.
\end{proof}

\section{The logarithmic terms}\label{invert}

Define real sequences $P,e$ by taking the coefficient of $s^3$ in
$\Phi,E$, respectively, at $t=t_*$ along the curve
\[
                 (u_1,u_2,u_3)=(1+s,1,(1+s)^{-1}).
\]
Then $P$ grows at most cubically, $e$ decreases exponentially, and
$e=L_*P$ because $\Phi$ vanishes to third order and $\lambda$ has
zero constant term. Put
\[
 \Delta(\theta)=\tfrac12\prod_{l<m}(\ii\theta_l-\ii\theta_m).
\]
At $\delta=0$ the cubic terms are
\begin{equation}\label{cubic}
 \Phi_\theta=\Delta(\theta)P+O(|\theta|^4),\qquad
 E_\theta=\Delta(\theta)e+O(|\theta|^4).
\end{equation}
Indeed the Vandermonde product in the $u_l$ restricts to
$2s^3+O(s^4)$ on the curve. The first error in \eqref{cubic} is
componentwise with polynomial growth in the indices, and the second
holds in each $\HH_m$.

\begin{lemma}\label{log}
On a fixed input in $\Sch$, $T$ has an expansion of the form
\eqref{series} in every $\HH_m$, with coefficients in $\Sch$.
The same holds for $K$ after pairing on both sides with vectors
in $\Sch$. In these expansions each polynomial in $\log\delta$
has degree at most one and the first possible logarithm is at
order three. Its coefficients are
\begin{equation}\label{rankone}
 K_{3,1}=\kappa P(JP)\T,\qquad
 T_{3,1}=\kappa e(JP)\T
\end{equation}
for the same positive constant $\kappa$.
\end{lemma}

\begin{proof}
The regular term $\mathcal A$ of \eqref{operators} is smooth by
Proposition~\ref{bounded} and its proof. In the two singular integrals
the numerators after pairing are smooth to every finite order, since
a vector in $\Sch$ has all polynomial moments. For the output of $\mathcal B$
use \eqref{error} in each $\HH_m$.

Use polar coordinates $\theta=r\omega$ in the plane of sum zero.
The linear term of $\lambda$ vanishes because the angles sum to zero.
By \eqref{elliptic} and symmetry under $\theta\mapsto-\theta$ followed
by conjugation,
\[
 \lambda=\delta+r^2 Q_2(\omega)+R,\qquad
 R=O(r^3+\delta r^2),
\]
where $Q_2$ is a real positive definite quadratic form. Outside a
small disk all integrals are smooth at zero. Within the disk expand
$1/\lambda$ by the finite geometric identity about
$\lambda_0=\delta+r^2 Q_2(\omega)$.

Here and below a smooth remainder contributes its ordinary Taylor
polynomial. To justify the expansion through order $N$, assign
weight one to $r$ and two to $\delta$. The remainder
$(-R/\lambda_0)^k/\lambda$ times a smooth amplitude has $j$th
$\delta$ derivative bounded by
$C_j(r+\sqrt\delta)^{k-2-2j}$ for $0\le j\le N$, by the product rule
and \eqref{elliptic}. Choosing $k>2N+2$ makes this term $C^N$ after
integration. For a retained denominator $\lambda_0^h$, take a Taylor
polynomial of the numerator of sufficiently high degree that the
remainder vanishes to weighted order greater than $2h+2N$.
The same estimate applies. These bounds also justify the expansions
in the stated weighted norms.

Odd homogeneous terms integrate to zero by $\omega\mapsto-\omega$.
Putting $v=r^2$, the remaining radial integrals are multiples of
\[
              \delta^d\int_0^b
              \frac{v^a}{(\delta+Q_2(\omega)v)^h}\,dv .
\]
Substitution of the denominator as variable gives at most one
logarithm, at order $d+a+1-h$. A term with $k$ copies of $R$ has
$h=k+1$ and numerator of weight at least $6+3k$ by alternation of
both factors. Thus $d+a+1-h\ge3+k/2$. Only the product of the two
cubic terms at $k=0$ can contribute at order three.

For $c>0$ the coefficient of $\delta^3\log\delta$ in
$\int_0^{\sqrt b}r^7/(\delta+cr^2)\,dr$ is $1/(2c^4)$.
By \eqref{cubic} and $\Psi=-J\Phi$, the remaining angular factor in
both integrals is $-\Delta(\omega)^2$, nonnegative and positive
except in finitely many directions. Integrating it against
$1/(2Q_2(\omega)^4)$ with the positive measure normalization gives
the common $\kappa$ in \eqref{rankone}.
\end{proof}

\subsection{Inversion}
For $\delta>0$ let $R_\delta=L(t)^{-1}=KT^{-1}$, and on $\Sch$ set
$R_0=K(0)T(0)^{-1}$. By Proposition~\ref{bounded}, $R_0$ takes values
in $\ell^2$ and $L_*R_0=I$ on $\Sch$. No bounded inverse of $L_*$
on all of $\ell^2$ is needed.

On a fixed input in $\Sch$ invert the expansion of $T$ recursively,
starting with $T(0)^{-1}$. All coefficient vectors lie in $\Sch$.
Multiplying the truncation through order $N$ by $T$ gives the input
with residual $o(\delta^N)$ in each $\HH_m$. Indeed only finitely many
fixed coefficient vectors occur, and expanding one order further
absorbs any fixed power of the logarithm in a remainder. The uniform
bounds for $T^{-1}$ in Proposition~\ref{bounded} show that the
truncation approximates the true inverse to that precision. Since
$K$ maps $\HH_5$ uniformly to $\ell^2$, multiplication by $K$ gives
the expansion of $R_\delta$ in pairings of vectors in $\Sch$.

Each logarithm in the product costs at least three powers of $\delta$.
Let $D_m$ denote the coefficient of $\delta^{3m}(\log\delta)^m$ in
$R_\delta$, so $D_0=R_0$. Comparing just these coefficients in
$R_\delta T=K$ gives
\[
 D_1 T(0)+R_0 T_{3,1}=K_{3,1},\qquad
 D_m T(0)+D_{m-1}T_{3,1}=0\quad(m\ge2).
\]
For this comparison one may multiply the formal series, since the
recursive construction already identifies their product with the
asymptotic expansion in each pairing. Put
\begin{equation}\label{uv}
 u=P-R_0e,\qquad v\T=(JP)\T T(0)^{-1}.
\end{equation}
Then \eqref{rankone} gives
\begin{equation}\label{Dm}
 D_1=\kappa u v\T,\qquad D_m=-\kappa D_{m-1}e v\T\quad(m\ge2).
\end{equation}

\begin{lemma}\label{tests}
Proposition~\ref{expansion} follows from the two inequalities
\begin{equation}\label{conditions}
                      u(o)\ne0,\qquad (Ju)\T e\ne0 .
\end{equation}
\end{lemma}
\begin{proof}
If $u(o)\ne0$ then $P\ne0$ because $e=L_*P$. As $T(0)$ is a
bijection of $\Sch$, the functional $v\T$ is nonzero. From
$R_\delta\T=JR_\delta J$ and uniqueness of the expansion, $JD_1$
is symmetric. Its rank-one form forces $v=\alpha Ju$ for some
$\alpha\ne0$ (compare the row and column at $o$).
Iterating \eqref{Dm} now yields
\begin{equation}\label{powers}
 D_m(o,o)=\kappa\alpha\,u(o)^2
        \bigl(-\kappa\alpha\,(Ju)\T e\bigr)^{m-1},\qquad m\ge1 .
\end{equation}
The first inequality in \eqref{conditions} ensures that the first
logarithm survives at the origin. The second ensures that the ratio
of successive coefficients is nonzero. Apply \eqref{origin}.
\end{proof}

\section{The two corner estimates}\label{corner}

We have $L_*u=0$ pointwise by \eqref{uv}. The polynomial growth of
$P$ and exponential decay of the kernel justify the products here.
All vectors used below are real by conjugation under
$\theta\mapsto-\theta$. For a finitely supported real vector $w$ put
\[
 p=P-w,\qquad z=e-L_*w,\qquad h=R_0 z .
\]
Subtracting $w$ will reduce the error in the energy estimate. Indeed $L_*$ is injective on $\ell^2$ by \eqref{energy},
so $R_0 L_*w=w$ and $u=p-h$. Also $(Ju)\T e=(Ju)\T z$, since
$L_*\T Ju=0$. Define $B\ge0$, $g$ and $\mathcal D$ by
\begin{equation}\label{scalars}
 B^2=\sum_{i,j\ge0}\left(\sum_{a\ge i}z(a,j)\right)^2,\qquad
 g=(Jp)\T z,\qquad
 \mathcal D(h)^2=\sum_b\|\nabla_b h\|_2^2.
\end{equation}

\begin{lemma}\label{est}
With $C$ as in \eqref{energy},
\[
 |u(o)-p(o)|\le CB/\sqrt2,\qquad |(Ju)\T e-g|\le CB^2 .
\]
\end{lemma}
\begin{proof}
Summation by parts pairs $\sum_{a\ge i}z(a,j)$ with
$f(i,j)-f(i-1,j)$, where $f(-1,j)=0$. Thus
$|z\T f|\le B\mathcal D(f)$ on $\ell^2$. As $L_*h=z$,
\[
 \mathcal D(h)^2\le C h\T z\le CB\mathcal D(h).
\]
The two boundary edges at $o$ give $2|h(o)|^2\le\mathcal D(h)^2$.
For the second estimate apply the summation bound to $Jh$ and use
$\mathcal D(Jh)=\mathcal D(h)$.
\end{proof}

\begin{proof}[Completion of the proof of Proposition~\ref{expansion}]
Take $w=(\mathbf1_{(0,0)}+\mathbf1_{(0,1)})/2$ for $G$ and $w=0$
for $H$, where the indicators are unit vectors. The following are
strict rational bounds. We give the calculation immediately below.
\begin{equation}\label{table}
\begin{array}{c|rccc}
 &C&p(o)&g&B^2\\ \hline
 G&21&(7.7,7.8)&(9.1,9.2)&(0.147,0.148)\\
 H&12&(2.9,3.0)&(0.146,0.147)&(0.009,0.010)
\end{array}
\end{equation}
In both rows $p(o)^2>C^2B^2/2$ and $g>CB^2$. In particular, in
the second row $g-CB^2>0.146-12(0.010)=0.026$.
Lemma~\ref{est} proves \eqref{conditions}, and Lemma~\ref{tests}
gives the result.
\end{proof}

\subsection{Exact evaluation of the corner terms}\label{calculation}
The calculation takes place in $\mathbb K[s]/(s^4)$, where
$\mathbb K=\mathbb Q(\sqrt{105},\sqrt{-3})$ for $G$ and
$\mathbb K=\mathbb Q(\sqrt2,\sqrt5)$ for $H$. Substitute the curve of
\S\ref{invert} into the waves and \eqref{error}. Starting with
the constant value of $b$ in \S\ref{waves}, two Newton steps for
$b^2-\ell b+uv=0$ suffice because the root is simple. This represents
each field and error as a sum of terms $[s^3]c(s)X(s)^iY(s)^j$.

For $G$ add the term $-s^2(1+s)0^i s^j/2$ before extraction to
subtract $w$, with $0^0=1$. Since $[v]r(v)=0$, only the third
direction contributes to $(I-L_*)w$. The generating function of
$-L_*w$ on $i=0$ is $-(1+v)(1-r(t_*v))/2$ and it vanishes off
this axis. Using $\sum_\rho c_\rho=-1$, its coefficient at $j$ is
\[
 \tfrac12\sum_\rho c_\rho
 \bigl((1+1/a_\rho)a_\rho^j-0^j/a_\rho\bigr),\qquad a_\rho=t_*/\rho .
\]
Add $s^3$ times this expression on the axis to the error.
For example, summing the field amplitudes at $o$ gives
$p(o)=2431/30-394273\sqrt{105}/55125$ for $G$.

To form the inner tail sum in \eqref{scalars} replace $c$ by
$c/(1-X)$ in each error term. To form $Jp$ interchange $X,Y$ in
the field. For two terms with independent variables $s,h$ their
pairing is
\[
 [s^3 h^3]\frac{c(s)d(h)}
 {(1-X(s)U(h))(1-Y(s)V(h))}.
\]
This follows by geometric summation. In each product one factor
comes from an error term, whose constant bases have modulus strictly
less than one. The other bases have modulus at most one at zero.
Consequently absolute convergence persists after the required
differentiations.

The first reciprocal factor is
computed modulo $s^4$ as
\[
 \sum_{k=0}^3
 \frac{(X(s)-X(0))^k U(h)^k}{(1-X(0)U(h))^{k+1}}.
\]
Expand the other factor likewise and multiply modulo $(s^4,h^4)$.
After cancellation of the conjugate poles the real radicals $\sqrt d$
are bounded between $m/10^{12}$ and $(m+1)/10^{12}$, where
$m=\lfloor\sqrt{10^{24}d}\rfloor$. Rational comparison gives
\eqref{table}. The accompanying \source{corner.py}{\texttt{corner.py}}
implements precisely these operations.

\appendix
\section{Comparison with the formal proofs}\label{lean}

The two Lean formalizations establish Theorem~\ref{main} independently
of the auxiliary computation in \S\ref{calculation}. For $G$, the
condition that each entry has a neighbor differing by one in its row
is equivalent to the absence of singleton runs. The formal proof
identifies this count with the one defined by maximal intervals on
one-based labels. For $H$ the formal definition requires an odd
number of labels in every nonempty interval in a row that cannot
extend at either end. Shifting all labels by one preserves lengths.
The expanded conclusions are
\begin{center}
\small
\begin{tabular}{@{}ll@{}}
$G$ & \source{1a/AstraLive/YoungRuns1a/IntervalTheorem.lean}{\texttt{YoungRuns1a.maximal\_interval\_nonrecurrence}}\\
$H$ & \source{1b/AstraLive/HConclusion.lean}{\texttt{YoungRuns.odd\_tableau\_count\_not\_p\_recursive}}.
\end{tabular}
\end{center}

There are two differences in the analytic argument. First, the formal
proofs use $s=t_*-t$. Since $\delta=3r'(t_*)s+O(s^2)$, the first
occurrence of each logarithmic degree is unchanged. Second, they
use the ordinary alternating column on the input side of the integral
in \eqref{operators}. They invert the constant product on rapidly
decreasing vectors and allow one extra order in the remainder to
compensate for the $O(1/s)$ subcritical inverse bound. The corner
estimates are proved within Lean in both cases.

The \source{VERIFICATION.md}{verification guide} records the two
builds with Lean 4.36.0 and pinned dependencies. The source is
available at \href{\repo/tree/main/results/young-runs}{\texttt{github.com/vzhu08/math-results}} in
\texttt{results/young-runs}.

\end{document}